\documentclass[11pt,a4paper]{article}
\usepackage{fullpage}
\usepackage[utf8]{inputenc}
\usepackage[T1]{fontenc}
\ifdefined\XeTeXversion\PassOptionsToPackage{xetex}{hyperref}\else\ifdefined\pdfoutput\pdfoutput=1\fi\fi

\usepackage{amsmath}
\usepackage{amsfonts}
\usepackage{amssymb}
\usepackage{mathtools}

\usepackage{lmodern}
\usepackage{mathrsfs}
\ifdefined\XeTeXversion
  \IfFileExists{dsfont.sty}{\usepackage{dsfont}\let\mathbbm\mathds}{}
\fi
\ifdefined\mathbbm\else
  \IfFileExists{bbm.sty}{\usepackage{bbm}}{%
    \IfFileExists{dsfont.sty}{\usepackage{dsfont}\let\mathbbm\mathds}{\let\mathbbm\mathbf}}
\fi

\usepackage[parfill]{parskip}
\usepackage{array}

\usepackage{graphicx}
\usepackage[font=small,labelfont=bf]{caption}
\usepackage{tikz-cd}

\usepackage{verbatim}
\usepackage{amsthm}

\usepackage[colorlinks=true, allcolors=blue]{hyperref}
\usepackage[nameinlink]{cleveref}

\newtheorem{theorem}{Theorem}
\newtheorem{conjecture}{Conjecture}[section]
\newtheorem{corollary}{Corollary}[section]
\newtheorem{lemma}{Lemma}
\newtheorem{prop}{Proposition}

\theoremstyle{remark}

\theoremstyle{definition}

\crefname{prop}{proposition}{propositions}
\Crefname{prop}{Proposition}{Propositions}
\crefname{conjecture}{conjecture}{conjectures}
\Crefname{conjecture}{Conjecture}{Conjectures}

\newcommand{\NN}{\mathbb{N}}
\newcommand{\irr}{\mathfrak{Irr}}
\newcommand{\ZZ}{\mathbb{Z}}
\newcommand{\comp}{\mathrm{Comp}}
\newcommand{\ra}{\rightarrow}
\newcommand{\oo}{\mathbf{O}}
\newcommand{\ext}{\mathrm{ext}}
\newcommand{\id}{\mathrm{Ind}}
\newcommand{\FF}{\mathrm{F}}
\newcommand{\CC}{\mathbb{C}}
\newcommand{\ed}{\mathrm{End}}
\renewcommand{\hom}{\mathrm{Hom}}
\renewcommand{\ext}{\mathrm{Ext}}
\newcommand{\gl}{\mathbf{GL}}
\newcommand{\op}{\overline{\bP}}
\newcommand{\supp}{\mathrm{supp}}
\newcommand{\db}{\mathbf{d}}
\newcommand{\hra}{\hookrightarrow}
\newcommand{\hyp}{\mathrm{Hyp}}
\newcommand{\bX}{\mathbf{X}}
\newcommand{\gm}{{\mathbf{G}_m}}
\newcommand{\cc}{\mathrm{CC}}
\newcommand{\ep}{\mathbf{E}_\db}
\newcommand{\fm}{\mathfrak{m}}
\newcommand{\Z}{\mathrm{Z}}
\newcommand{\cf}{\mathcal{F}}
\newcommand{\ic}[1]{\mathrm{IC}(#1,\underline{\CC}_{#1})}
\newcommand{\cH}{\mathcal{H}}
\newcommand{\bS}{\mathbf{S}}
\newcommand{\uc}{\underline{\CC}}
\newcommand{\HH}{\mathbb{H}}
\newcommand{\bG}{\mathbf{G}}
\newcommand{\perv}{\mathrm{Perv}}
\newcommand{\tH}{\mathrm{H}}
\newcommand{\bU}{\mathbf{U}}
\newcommand{\bB}{\mathbf{B}}

\newcommand{\bP}{\mathbf{P}}
\newcommand{\siso}{\mathrm{SS}}
\newcommand{\gdb}{\mathbf{G}_\db}

\newcommand{\soc}{\mathrm{soc}}
\newcommand{\four}{\mathrm{Four}}

\hypersetup{pdftitle={Socle formulas and pole orders in type A via vanishing cycles}}
\title{Socle formulas and pole orders in type A via vanishing cycles}
\author{Johannes Droschl}
\date{\today}

\begin{document}
\maketitle
\begin{abstract}
    Let $\mathbf{C}$ be a rigid irreducible component of Lusztig's characteristic variety in type $A$ and let $\pi$ be the corresponding representation of a general linear group over a non-archimedean local field. We give a proof that $\pi$ is $\square$-irreducible. For an arbitrary component $\mathbf{D}$ with corresponding representation $\tau$, we identify the socle of $\pi\times\tau$ with the representation attached to the generic extension $\mathbf{C}*\mathbf{D}$ of Aizenbud-Lapid. We also compute in this case the pole orders of the analytic intertwining operators as dimensions of Hom spaces attached to generic elements in $\mathbf{C}$ and $\mathbf{D}$. We use the geometric interpretation of these operators and combine it with vanishing cycle computations to obtain the results.
\end{abstract}
\section{Introduction}
Let $\FF$ be a non-archimedean local field with normalized absolute value $\lvert-\rvert_\FF$.
Although the complex representation theory of $\gl_n(\FF)$ is by now well understood and several proofs of the local Langlands correspondence are available in this context, see for example, \cite{HarrisTaylor2001,Henniart2000,FarguesScholze2026Geometrization}, the structure of parabolically induced representations is still only partially understood.
These structures are the subject of several conjectures of Geiss and Schröer and of Lapid and Mínguez.
Many of these conjectures have precise analogues in the theory of quantum algebras.
In \cite{Droschl2026Jantzen} the author used rational intertwining operators to obtain results towards these conjectures. In this note we show how these techniques can be used to prove several cases of the above conjecture.

A seemingly related problem is the computation of the characteristic cycles and singular supports of perverse sheaves on stacks of Langlands parameters, and indeed such computations are at the technical heart of this note.
Lusztig conjectured that the singular support of the simple perverse sheaf attached to an orbit of a Dynkin quiver in type $A$ is always irreducible \cite[\S13.7(a)]{Lusztig1991Quivers}.
Kashiwara and Saito gave the first counterexample for $A_5$ in \cite[Theorem~7.2.1]{KashiwaraSaito1997}.
In general, computing the multiplicities of the irreducible components of these characteristic cycles remains an almost intractable problem. Moreover, a general description of these multiplicities in terms of the corresponding smooth representations is still missing.
In \Cref{T:detection} we can give for certain irreducible components such a representation-theoretic counterpart.

Let us introduce the notation needed to state the conjectures and results of this note.
For $\mathbf{d}=(d_i)_{i\in\ZZ}\in\bigoplus_{i\in\ZZ}\NN$, put $n=\sum_i d_i$ and let $\irr_{\mathbf{d}}$ be the set of isomorphism classes of irreducible smooth complex representations of $\gl_n(\FF)$ with cuspidal support
\[\sum_{i\in\ZZ}d_i[\lvert-\rvert_\FF^i].\]
Lusztig associates to $\mathbf{d}$ a Lagrangian subvariety $\mathbf{\Lambda}(\mathbf{d})\subseteq T^*\mathbf{E}_{\mathbf{d}}$.
Its set of irreducible components, denoted by $\comp_{\mathbf{d}}$, is in bijection with $\irr_{\mathbf{d}}$. We write $\pi_{\mathbf{C}}$ for the representation corresponding to $\mathbf{C}\in\comp_{\mathbf{d}}$.
Given components $\mathbf{C}_i\in\comp_{\db_i}$, write $\pi_i=\pi_{\mathbf{C}_i}$ for $i=1,2$. We denote by $\mathbf{C}_1*\mathbf{C}_2$ their generic extension in the sense of Aizenbud and Lapid \cite{AizLap}.
The points of $\mathbf{\Lambda}(\mathbf{d})$ parametrize the module structures for the preprojective algebra $\Pi$ on the fixed graded space of dimension vector $\mathbf{d}$, and $\bG_{\mathbf{d}}$ acts by conjugation. We recall the precise notations and definitions in \Cref{S:prelim}.
A component $\mathbf{C}\in\comp_{\mathbf{d}}$ is called \emph{rigid} if it contains an open $\bG_{\mathbf{d}}$-orbit.
An irreducible representation $\pi$ of $\gl_n(\FF)$ is called \emph{$\square$-irreducible} if the normalized induced representation $\pi\times\pi$ of $\gl_{2n}(\FF)$ is irreducible.
We recall the following conjecture.
\begin{conjecture}[Geiss-Schröer, Lapid-Mínguez]\label{Conj:rigid}
    For every $\mathbf{C}\in\comp_{\db}$ one has
    \[\mathbf{C}\text{ is rigid} \,\Longleftrightarrow\, \pi_{\mathbf{C}}\text{ is }\square\text{-irreducible}.\]
\end{conjecture}

The implication from rigidity to $\square$-irreducibility was conjectured by Geiss and Schröer in the language of the dual canonical basis \cite[Conjecture~5.3(2)]{GeissSchroer2005Extension}.
Lapid and Mínguez state the equivalence in \cite[Conjecture~1.1]{lapid2018geometric} and \cite[Conjecture~3.4.C]{LapMin25}.
They prove it for regular multisegments in \cite[Theorem~1.2]{lapid2018geometric} and for multisegments without repeated segments in \cite[Theorem~1.1]{LapidMinguez2026Socle}.

The second conjecture concerns the socle.
\begin{conjecture}[{Lapid-Mínguez, \cite[Conjecture~5.1]{LapMin25}}]
    For all $\mathbf{C}_1\in\comp_{\db_1}$ and $\mathbf{C}_2\in\comp_{\db_2}$ there is an embedding
    \[\pi_{\mathbf{C}_1*\mathbf{C}_2}\hra \pi_1\times\pi_2.\]
\end{conjecture}
If either factor is $\square$-irreducible, the product has a simple socle \cite[Theorem~4.1.B]{LapMin25}, so the conjecture determines this socle.
Lapid and Mínguez prove the conjecture when one factor is regular and rigid \cite[Theorems~6.4 and~6.5]{LapMin25}, and more generally when one factor is rigid and its multisegment has no repeated segments \cite[Theorem~1.1]{LapidMinguez2026Socle}.

A crucial tool to understand these representations are the standard intertwining operators, or $R$-matrices in the case of quantum algebras, see \cite{KKKO2015Simplicity}. For the standard intertwining operator $J_{\pi_1,\pi_2}(s)$ of \cite[Theorem~IV.1.1]{Waldspurger2003Plancherel}, write $\Lambda(\pi_1,\pi_2)$ for its pole order at $s=0$. Following \cite[\S4.1]{LapidMinguez2026Socle}, denote its leading coefficient by
\[J_{\pi_1,\pi_2}\colon\pi_2\times\pi_1\ra\pi_1\times\pi_2.\]
Write $\hom(\mathbf{C}_1,\mathbf{C}_2)$ and $\ext^1(\mathbf{C}_1,\mathbf{C}_2)$ for the generic dimensions of the corresponding spaces for the preprojective algebra.
We write from now on $\mathbf{C}_i$ for the irreducible component corresponding to $\pi_i$, $i=1,2$.
\begin{conjecture}[{\cite[Conjecture~4.1]{Dro25}}]\label{Conj:poles}
    For all $\mathbf{C}_1\in\comp_{\db_1}$ and $\mathbf{C}_2\in\comp_{\db_2}$ one has
    \[\Lambda(\pi_2,\pi_1)=\hom(\mathbf{C}_1,\mathbf{C}_2).\]
\end{conjecture}
This equality is known when one factor is regular and rigid \cite[Theorem~1]{Dro25}.
Moreover,
\[\hom(\mathbf{C}_1,\mathbf{C}_2)-\ext^1(\mathbf{C}_1,\mathbf{C}_2)
\le \Lambda(\pi_2,\pi_1)\le\hom(\mathbf{C}_1,\mathbf{C}_2)\]
by \cite[Theorem~5.5]{Droschl2026Jantzen}.
In particular, the pole formula holds in both orders when $\ext^1(\mathbf{C}_1,\mathbf{C}_2)=0$.

We prove the following statements in \Cref{C:square} and \Cref{T:poles-socles}.
\begin{theorem}
    Let $\mathbf{C}_1\in\comp_{\db_1}$ be rigid and let $\mathbf{C}_2\in\comp_{\db_2}$ be arbitrary.
    Then $\pi_1$ is $\square$-irreducible and
    \[
     \Lambda(\pi_1,\pi_2)=\hom(\mathbf{C}_2,\mathbf{C}_1),\,
     \soc(\pi_1\times\pi_2)=\pi_{\mathbf{C}_1*\mathbf{C}_2}.
    \]
\end{theorem}
Let us comment on the general strategy of the proof. To an irreducible representation $\sigma\in\irr_{\mathbf{d}}$, one associates a perverse sheaf $\mathrm{IC}_\sigma$ on $\ep$ with singular support $\siso(\mathrm{IC}_\sigma)\subseteq\mathbf{\Lambda}(\mathbf{d})$. By \cite[Theorem~5.5]{Droschl2026Jantzen}, if $\Lambda(\pi_1,\pi_2)=\hom(\mathbf{C}_2,\mathbf{C}_1)$, then $\mathbf{C}_1*\mathbf{C}_2\subseteq\siso(\mathrm{IC}_\sigma)$ for every irreducible constituent $\sigma$ of the image of $J_{\pi_1,\pi_2}$. When $\mathbf{C}_2=\mathbf{C}_1$ is rigid, this pole equality holds and $\mathbf{C}_1*\mathbf{C}_1$ is again rigid. To deduce $\square$-irreducibility in \Cref{C:square}, we therefore show that for every rigid $\mathbf{C}_1$ and every $\pi_2\in\irr_{\db_1}$,
\[\mathbf{C}_1\subseteq\siso(\mathrm{IC}_{\pi_2})\,\Longrightarrow\,\pi_2\simeq\pi_1.\]
The argument in \Cref{T:detection} can be sketched as follows.
We use the geometric reinterpretation of the intertwining operator $J_{\pi_2,\pi_1}$ of \cite{Droschl2026Jantzen} to construct a nonzero morphism of simple perverse sheaves
\[\mathrm{IC}_{\pi_1}\boxtimes\mathrm{IC}_{\pi_2}\longrightarrow\mathrm{IC}_{\pi_2}\boxtimes\mathrm{IC}_{\pi_1}.\]
This implies the first claim. To construct this nonzero morphism we use a vanishing-cycle calculation with respect to a nonzero function $f$, whose construction uses the rigidity of $\mathbf{C}_1$. The main technical difficulties are concentrated in this computation and can be found in \Cref{S:vanishing}.
The following strategy has been inspired by \cite[proof of Corollary~3.4]{LapidMinguez2026Socle}.
For the pole and socle formulas, we first replace $\pi_1$ by $\pi_1^{\times N}$ for $N$ sufficiently large. The vanishing-cycle calculation in \Cref{prop:top-restriction}, together with rigid cancellation, proves the formula for the socle and gives
\[\Lambda(\pi_1^{\times N},\pi_2)=\hom(\mathbf{C}_2,\mathbf{C}_1^{\oplus N}).\]
The bounds on the pole orders and cancellation for $\square$-irreducible representations then give the formulas for $N=1$.
\subsection*{AI disclosure}
This note has been written with the assistance of AI (ChatGPT Astra 6.2). The main outline of the proof is due to the author, but in particular the technical arguments in \Cref{S:vanishing} have been written and audited with the help of this system. All mathematical content was checked by the authors, who take full responsibility
for the paper.

\subsection*{Acknowledgements}
The author was
supported by a research grant (VIL53023) from VILLUM FONDEN.
\counterwithin{theorem}{section}
\counterwithin{lemma}{section}
\counterwithin{prop}{section}
\counterwithin{conjecture}{section}
\section{Preliminaries}\label{S:prelim}
We recall now the necessary representation-theoretic and geometric background.
\subsection{Lusztig's characteristic variety}
Let $Q$ be the equioriented quiver of type $A_\infty$,
\[\cdots\ra i-1\ra i\ra i+1\ra\cdots.\]
For a finitely supported dimension vector $\mathbf{d}=(d_i)_{i\in\ZZ}$, the representation space and the group acting by change of basis are
\[\mathbf{E}_{\mathbf{d}}\coloneq \bigoplus_i\hom(\CC^{d_i},\CC^{d_{i+1}}), \, \bG_{\mathbf{d}}\coloneq \prod_i\gl(\CC^{d_i}).\]
The trace pairing identifies $\mathbf{E}_{\mathbf{d}}^*$ with the representation space for the opposite orientation.
Thus $T^*\mathbf{E}_{\mathbf{d}}=\mathbf{E}_{\mathbf{d}}\times\mathbf{E}_{\mathbf{d}}^*$ parametrizes representations of the doubled quiver
\[\cdots\rightleftarrows i-1
\mathrel{\mathop{\rightleftarrows}\limits^{q_{i-1}}_{\xi_{i-1}}} i
\mathrel{\mathop{\rightleftarrows}\limits^{q_i}_{\xi_i}} i+1
\rightleftarrows\cdots.\]
The trace pairing identifies $\mathfrak{g}_{\mathbf{d}}^*$ with $\mathfrak{g}_{\mathbf{d}}=\bigoplus_i\ed(\CC^{d_i})$.
In this identification the moment map is
\[
\mu\colon T^*\mathbf{E}_{\mathbf{d}}\ra\mathfrak{g}_{\mathbf{d}},
\, (q_i,\xi_i)_{i\in\ZZ}\longmapsto
  (\xi_i q_i-q_{i-1} \xi_{i-1})_{i\in\ZZ}.
\]
Lusztig's characteristic variety is $\mathbf{\Lambda}(\mathbf{d})\coloneq\mu^{-1}(0)$.
The preprojective algebra $\Pi$ is the path algebra of the doubled quiver modulo the relations
\[q_{i-1}\xi_{i-1}=\xi_i q_i \,(i\in\ZZ).\]
Thus $\mathbf{\Lambda}(\mathbf{d})$ parametrizes $\Pi$-modules of dimension vector $\mathbf{d}$.
Its irreducible components form the finite set $\comp_{\mathbf{d}}$.
They are the conormal closures $\mathbf{C}_\oo\coloneq \overline{T^*_\oo\mathbf{E}_{\mathbf{d}}}$ as $\oo$ runs over the $\bG_{\mathbf{d}}$-orbits in $\mathbf{E}_{\mathbf{d}}$.

Throughout the note, all sheaf functors are understood to be derived.
Write $\ic{\oo}$ for the perverse intermediate extension of $\uc_\oo[\dim\oo]$ to $\overline{\oo}$, viewed as a complex on $\mathbf{E}_{\mathbf{d}}$.
These are all the simple $\bG_{\mathbf{d}}$-equivariant perverse sheaves on $\mathbf{E}_{\mathbf{d}}$.
For a constructible complex $\cf$ on $\mathbf{E}_{\mathbf{d}}$, write $\siso(\cf)\subseteq T^*\mathbf{E}_{\mathbf{d}}$ for its singular support and $\cc(\cf)$ for its characteristic cycle \cite[Chapters~V and~IX]{KashiwaraSchapira1990Sheaves}.

\begin{lemma}[{Lusztig, \cite[Corollary~13.6]{Lusztig1991Quivers}}]\label{L:lusztig}
    The singular support of $\ic{\oo}$ is a union of irreducible components of $\mathbf{\Lambda}(\mathbf{d})$.
    Its characteristic cycle contains $\mathbf{C}_{\oo}$ with multiplicity one.
\end{lemma}

\subsection{Generic extensions}
For $\mathbf{C}_1\in\comp_{\db_1}$ and $\mathbf{C}_2\in\comp_{\db_2}$, write $\hom(\mathbf{C}_1,\mathbf{C}_2)$ and $\ext^1(\mathbf{C}_1,\mathbf{C}_2)$ for the generic values of $\dim\hom_\Pi(x_1,x_2)$ and $\dim\ext^1_\Pi(x_1,x_2)$ on $\mathbf{C}_1\times\mathbf{C}_2$.
The product $\mathbf{C}_1*\mathbf{C}_2$ of Aizenbud and Lapid is the closure of the locus of middle terms of exact sequences
\[0\ra x_2\ra z\ra x_1\ra0\]
for $(x_1,x_2)\in\mathbf{C}_1\times\mathbf{C}_2$ with $\dim\ext^1_\Pi(x_1,x_2)=\ext^1(\mathbf{C}_1,\mathbf{C}_2)$.
It belongs to $\comp_{\db_1+\db_2}$ \cite[Theorem~3.1]{AizLap}.
If $\ext^1(\mathbf{C}_1,\mathbf{C}_2)=0$, then the generic extensions split and $\mathbf{C}_1*\mathbf{C}_2=\mathbf{C}_2*\mathbf{C}_1$ is the closure of the direct-sum locus \cite[Corollary~3.3]{AizLap}.
We also recall the Euler form of $Q$. Writing $\db_j=(d_{i,j})_{i\in\ZZ}$ for $j=1,2$, we have
\[\langle\db_1,\db_2\rangle\coloneq \sum_i d_{i,1} d_{i,2}-\sum_i d_{i,1} d_{i+1,2}.\]

\subsection{Representation theory}
Let $\irr_n$ be the set of isomorphism classes of irreducible smooth representations of $\gl_n(\FF)$ and let $\irr\coloneq\bigcup_{n\in\NN}\irr_n$.
For smooth complex representations $\pi_1$ of $\gl_m(\FF)$ and $\pi_2$ of $\gl_n(\FF)$, write $\pi_1\times\pi_2$ for the normalized parabolic induction of $\pi_1\otimes\pi_2$ to $\gl_{m+n}(\FF)$ from the standard upper block triangular parabolic.
Fix an irreducible smooth complex cuspidal representation $\rho$ of $\gl_r(\FF)$.
On its cuspidal line $\{\rho\lvert\det\rvert_\FF^i:i\in\ZZ\}$, the segment $[i,j]_\rho$ corresponds to the indecomposable interval representation of $Q$ supported on $i,\ldots,j$.
Thus a $\bG_{\mathbf{d}}$-orbit $\oo$ determines a multisegment, and we write $\Z_\rho(\oo)$ for the irreducible representation of $\gl_{r\sum_i d_i}(\FF)$ attached to it by Zelevinsky's classification \cite{Zel80}.
The map
\[\Z_\rho\colon \{\bG_{\mathbf{d}}\text{-orbits in }\ep\}\ra\irr\]
has as its image precisely those representations whose cuspidal support is
$\sum_{i\in\ZZ}d_i[\rho\lvert\det\rvert_\FF^i]$
and we denote this image by $\irr_{\rho,\mathbf{d}}$.
We write for $\pi=\Z_\rho(\oo)$ the representation $\pi_{\mathbf{C}_{\oo}}\coloneq \Z_\rho(\oo),\, \mathrm{IC}_\pi\coloneq \ic{\oo}.$

\subsubsection{Poles of intertwining operators}
Let $\pi_1$ and $\pi_2$ be irreducible representations of $\gl_m(\FF)$ and $\gl_n(\FF)$, respectively.
In $\bG=\gl_{m+n}(\FF)$ let $\bP=\bP_{m,n}$ be the standard upper block triangular parabolic with unipotent radical $\bU$, and let $\op$ be its opposite.
Put $\sigma_s\coloneq (\pi_1\lvert\det\rvert_\FF^s)\otimes\pi_2$.
Let $w$ be the block permutation with $w\bP_{n,m}w^{-1}=\op$.
On the Levi subgroup of $\bP_{n,m}$ take the inducing representation $\sigma_s\circ\mathrm{Ad}(w)$.
Then
\[\pi_2\times(\pi_1\lvert\det\rvert_\FF^s)\xrightarrow{\sim} \id_{\op}^\bG\sigma_s,\, f\mapsto f(w^{-1}\,\cdot).\]
In this realization the standard intertwining operator is the meromorphic continuation of
\[J_{\pi_1,\pi_2}(s)\colon \id_{\op}^\bG\sigma_s\ra
\id_{\bP}^\bG\sigma_s=(\pi_1\lvert\det\rvert_\FF^s)\times\pi_2,\,
(J_{\pi_1,\pi_2}(s)f)(g)=\int_\bU f(ug)\,\mathrm{d}u,\]
where $\mathrm{d}u$ is a Haar measure and induction is normalized.
Following \cite{Droschl2026Jantzen}, write $\Lambda(\pi_1,\pi_2)$ for its pole order at $s=0$ and write its leading coefficient as
\[J_{\pi_1,\pi_2}\coloneq \lim_{s\ra0}s^{\Lambda(\pi_1,\pi_2)}J_{\pi_1,\pi_2}(s) \colon \pi_2\times\pi_1\ra\pi_1\times\pi_2.\]

\subsection{Hyperbolic restriction}
For a complex $\bG$-variety $\bX$, write $D_c^b(\bX,\bG)$ for the bounded $\bG$-equivariant constructible derived category with $\CC$-coefficients in the classical topology, $\perv(\bX,\bG)$ for its middle perverse heart, and ${}^p\!\tH^j$ for perverse cohomology.

Let $\mathbf{d}=\db_1+\db_2$. For the decomposition $\CC^{d_i}=\CC^{d_{i,1}}\oplus\CC^{d_{i,2}}$ take
\[\chi\colon\gm\ra\gdb,\, \chi(a)_i=\mathrm{diag}(aI_{d_{i,1}},a^{-1}I_{d_{i,2}}).\]
The fixed loci are $\ep^0=\mathbf{E}_{\db_1}\times\mathbf{E}_{\db_2}$ and $\gdb^0=\bG_{\db_1}\times\bG_{\db_2}$. The attracting and repelling loci are
\[\ep^+\coloneq\{x\in\ep:\lim_{a\ra0}\chi(a)\cdot x\text{ exists}\},\,\ep^-\coloneq\{x\in\ep:\lim_{a\ra0}\chi(a^{-1})\cdot x\text{ exists}\}.\]
Let $i_\pm\colon\ep^\pm\hra\ep$ be the inclusions. The limit maps and their zero sections are denoted by
\[p^\pm\colon\ep^\pm\ra\ep^0,\, s_\pm\colon\ep^0\hra\ep^\pm.\]
Writing $\mathrm{For}_{\gdb}^{\gdb^0}$ for restriction of equivariance, set
\[\hyp^\pm\coloneq(p^\pm)_!i_\pm^*\mathrm{For}_{\gdb}^{\gdb^0}
  \colon D_c^b(\ep,\gdb)\ra D_c^b(\ep^0,\gdb^0).\]
Put $i=i_+s_+=i_-s_-$. Suppressing restriction of equivariance, contraction and adjunction give \cite[\S3, Lemma~6]{braden2003hyperbolic}
\[I_\pm(\cf)\colon\hyp^\pm\cf
  \simeq s_\pm^!i_\pm^*\cf\ra s_\pm^*i_\pm^*\cf=i^*\cf.\]
Restrict equivariance along $\chi$ and let $t\in\tH^2(B\gm,\CC)$ be the first Chern class of the weight-one character. The maps $I_\pm(\cf)$ become invertible after inverting $t$, see \cite{KhanRaviConcentration}, also \cite[Appendix~A.1]{Droschl2026Jantzen}. Thus
\[R_{\mathrm{hyp}}(\cf)\coloneq I_-(\cf)^{-1}\circ I_+(\cf)
  \in\bigl(\hom^\bullet_{D_c^b(\ep^0,\gm)}
  (\hyp^+\cf,\hyp^-\cf)[t^{-1}]\bigr)^0,\]
where $\hom^j(A,B)=\hom(A,B[j])$ and $\deg t=2$.

\subsection{Hyperbolic restriction and the leading intertwiner}
Let $\pi_i=\pi_{\mathbf{C}_i}\in\irr_{\rho,\db_i}$ for $i=1,2$, and let $\sigma\in\irr_{\rho,\db_1+\db_2}$. Set
\[m_j(\sigma)\coloneq
  [\,{}^p\!\tH^j(\hyp^+\mathrm{IC}_\sigma):
     \mathrm{IC}_{\pi_1}\boxtimes\mathrm{IC}_{\pi_2}\,],\]
where the multiplicity is taken in $\perv(\ep^0,\gdb^0)$.

\begin{theorem}[{\cite[Theorems~4.1, 5.4 and Corollary~4.3]{Droschl2026Jantzen}}]\label{T:jantzen}
    The sheaf $\hyp^\pm\mathrm{IC}_\sigma$ is a direct sum of shifts of simple objects of $\perv(\ep^0,\gdb^0)$.
    For \[k=\max\{j\in\ZZ:m_j(\sigma)>0\text{ for some }\sigma\}\] one has
    \[\Lambda(\pi_2,\pi_1)=k+\langle\db_2,\db_1\rangle,
      \, [\mathrm{im}\,J_{\pi_2,\pi_1}:\sigma]=m_k(\sigma)\,\text{for every }\sigma.\]
    If $m_j(\sigma)>0$, then
    \[j+\langle\db_2,\db_1\rangle\le\hom(\mathbf{C}'_1,\mathbf{C}'_2)\]
    for all $\mathbf{C}'_1\in\comp_{\db_1}$ and $\mathbf{C}'_2\in\comp_{\db_2}$ with
    $\mathbf{C}'_1\subseteq\siso(\mathrm{IC}_{\pi_1})$ and $\mathbf{C}'_2\subseteq\siso(\mathrm{IC}_{\pi_2})$.
\end{theorem}

\begin{theorem}[{\cite[Theorem~5.5]{Droschl2026Jantzen}}]\label{T:extzero}
    For $\mathbf{C}_i\in\comp_{\db_i}$ and $\pi_i=\pi_{\mathbf{C}_i}$, $i=1,2$, one has
    \[\Lambda(\pi_2,\pi_1)\le\hom(\mathbf{C}_1,\mathbf{C}_2).\]
    If $\ext^1(\mathbf{C}_1,\mathbf{C}_2)=0$, then $J_{\pi_2,\pi_1}$ is an isomorphism and, for every irreducible constituent $\Z_\rho(\oo)$ of its image, one has
    \[\mathbf{C}_1*\mathbf{C}_2\subseteq\siso\bigl(\ic{\oo}\bigr).\]
\end{theorem}

\section{Rigid modules}\label{S:rigid-modules}
In this section we record some useful properties of rigid modules.

\subsection{Quadratic functions at a rigid point}\label{S:rigid}
A $\Pi$-module $x$ is rigid if $\ext^1_\Pi(x,x)=0$.
A component is rigid if it contains such a module.
By \cite[\S4.1]{AizLap}, a component of $\mathbf{\Lambda}(\db)$ is rigid if and only if it has an open $\gdb$-orbit.
Fix a rigid component $\mathbf{C}_1\in\comp_{\db_1}$ and a point $x_1=(q,\xi)$ in its open orbit.
For $N\ge1$, identify the graded space of dimension vector $N\db_1$ with
$\bigoplus_i(\CC^{d_{i,1}}\otimes\CC^N)$ and let $\gl_N(\CC)$ act on the
second factor. Write
\[
\mathbf{C}_1^{\oplus N}
\coloneq \overline{\bG_{N\db_1}\cdot x_1^{\oplus N}}.
\]

\begin{lemma}\label{L:quadratic}
    For each $N\ge1$ there is a $\gl_N(\CC)$-invariant quadratic polynomial
    $f_N$ on $\mathbf{E}_{N\db_1}$ satisfying
    \[
    f_N(q^{\oplus N})=0,\, df_N(q^{\oplus N})=\xi^{\oplus N}.
    \]
    On the block diagonal one has
    \[
    f_N(u_1\oplus\cdots\oplus u_N)=\sum_{a=1}^N f_1(u_a),
    \, u_1,\ldots,u_N\in\mathbf{E}_{\db_1}.
    \]
    The graph of $df_N$ meets $\mathbf{\Lambda}(N\db_1)$ locally only at
    $x_1^{\oplus N}$, transversely to $\mathbf{C}_1^{\oplus N}$.
\end{lemma}
\begin{proof}
    Choose a symmetric bilinear form $B$ on $\mathbf{E}_{\db_1}$ whose graph
    is complementary to $T_{x_1}\mathbf{C}_1$. Such a form exists because
    the Lagrangians transverse to $T_{x_1}\mathbf{C}_1$ and those transverse
    to $0\oplus\mathbf{E}_{\db_1}^*$ form two nonempty open subsets of the
    irreducible Lagrangian Grassmannian. Every Lagrangian in their
    intersection is the graph of a symmetric form \cite[\S4.12, Lemma and Proposition~(i)]{Beilinson2016Holonomic}.
    For $v_{ab}\in\mathbf{E}_{\db_1}$, set
    \[
    f_N\bigl(q^{\oplus N}+(v_{ab})_{a,b=1}^N\bigr)
    \coloneq \sum_{a=1}^N\langle\xi,v_{aa}\rangle
    +\tfrac12\sum_{a,b=1}^N B(v_{ab},v_{ba}).
    \]
    Conjugation preserves the trace and the trace pairing, so $f_N$ is
    $\gl_N(\CC)$-invariant. Setting $v_{ab}=0$ for $a\ne b$ gives the
    restriction to the block diagonal. Until now, the above argument works also for not necessarily rigid components.
    Under the
    trace identification,
    \[
    T_{x_1^{\oplus N}}\mathbf{C}_1^{\oplus N}
    =T_{x_1}\mathbf{C}_1\otimes\ed(\CC^N),\,
    T_{x_1^{\oplus N}}\Gamma_{df_N}
    =\operatorname{graph}(B)\otimes\ed(\CC^N).
    \]
    These spaces are complementary by the choice of $B$ and it is here where the rigidity enters. Since
    $\mathbf{C}_1^{\oplus N}$ is the unique component containing the rigid
    point $x_1^{\oplus N}$, the intersection is locally isolated.
\end{proof}

\subsection{Rigid cancellation}\label{S:rigid-cancellation}
We recall the following cancellation properties.
\begin{prop}[{\cite[Proposition~5.1]{AizLap}}]
    Let $\mathbf{C}_1\in\comp_{\db_1}$ be rigid. The maps
    \[(-)*\mathbf{C}_1,\mathbf{C}_1*(-)\colon\comp_{\db_2}\ra\comp_{\db_1+\db_2}\]
    are injective.
\end{prop}
Its representation-theoretic counterpart is the following.
\begin{prop}[{\cite[Theorem~2.3, (R1) and (R4)]{LapidMinguez2026Socle}, \cite[Theorem~3.2 and Corollary~3.7]{KKKO2015Simplicity}}]
    Let $\pi_1\in\irr$ be $\square$-irreducible. The maps
    \[\soc((-)\times\pi_1),\soc(\pi_1\times(-))\colon\irr\ra\irr\]
    are injective.
\end{prop}
\section{Vanishing cycles}\label{S:vanishing}
In this section, we provide the main technical computations regarding vanishing cycles.
\subsection{Support of vanishing cycles}
Let $g\colon \bX\ra\CC$ be a holomorphic function on a complex manifold, $i\colon \bX_0=g^{-1}(0)\hra\bX$ the inclusion and $\psi_g$ the nearby-cycle functor.
In the bounded derived categories of complex-constructible sheaves of $\CC$-vector spaces, set
\[\Phi_g\colon D_c^b(\bX;\CC)\ra D_c^b(\bX_0;\CC),\,
\Phi_g\cf\coloneq \mathrm{Cone}\bigl(i^*\cf
             \xrightarrow{\mathrm{sp}}\psi_g\cf\bigr)[-1],\]
where $\mathrm{sp}$ is the specialization map.

\begin{theorem}[{\cite[Theorem~2.1 and Proposition~2.6]{Massey2001Microlocal}}]\label{T:vanishing-support}
    The functor $\Phi_g$ is $t$-exact for the middle perverse $t$-structure.
    For $\mathcal{P}\in\perv(\bX;\CC)$ the closed support of $\Phi_g\mathcal{P}$ is
    \[\supp(\Phi_g\mathcal{P}) =\{u\in\bX_0:(u,dg_u)\in\siso(\mathcal{P})\}.\]
    At each isolated point $u$ of this set, $(\Phi_g\mathcal{P})_u$ is a nonzero vector space in degree zero.
\end{theorem}

Fix $x_1=(q,\xi)$ in the open orbit of a rigid component $\mathbf{C}_1$ and take the functions of \Cref{L:quadratic}. Put $f=f_2$.
For simple equivariant perverse sheaves $\mathcal{P},\mathcal{Q}$ on $\mathbf{E}_{\db_1}$, the Thom-Sebastiani theorem gives
\[(\Phi_{f_1\boxplus f_1}(\mathcal{P}\boxtimes\mathcal{Q}))_{(q,q)}
\simeq(\Phi_{f_1}\mathcal{P})_q\otimes(\Phi_{f_1}\mathcal{Q})_q.\]
Put $g\coloneq f_1\boxplus f_1$ and let $w\in\bG_{2\db_1}$ be given by $w(u,v)=(v,u)$ on each graded piece.
Since $w\chi(a)w^{-1}=\chi(a^{-1})$, interchanging the blocks gives $w\colon \hyp^-\cf\simeq s^*\hyp^+\cf$, where $s(u,v)=(v,u)$.
On $\gm$-equivariant cohomology this interchange also inverts the acting torus, so $t\mapsto-t$.
\begin{lemma}\label{L:exchange}
    Let $\cf$ be a simple $\bG_{2\db_1}$-equivariant perverse sheaf on $\mathbf{E}_{2\db_1}$.
    Under the natural identifications
    \[\HH^\bullet_{\gm}\bigl((\Phi_g\hyp^\pm\cf)_{(q,q)}\bigr) \simeq (\Phi_f\cf)_{q\oplus q}\otimes\CC[t],\]
    the comparison $R_{\mathrm{hyp}}(\cf)$ acts as the identity after inverting $t$.
    Block interchange acts by $v\otimes h(t)\mapsto v\otimes h(-t)$.
    In particular $wR_{\mathrm{hyp}}(\cf)$ specializes to the identity at $t=0$.
\end{lemma}
\begin{proof}
    Near $q\oplus q$, $\Phi_f\cf$ is supported on $\{q\oplus q\}$ and concentrated in degree zero by \Cref{L:quadratic} and \Cref{T:vanishing-support}.
    By contraction and the local support of $\Phi_f\cf$,
\[
\bigl(\hyp^\pm(\Phi_f\cf)\bigr)_{(q,q)}
\simeq \bigl(s_\pm^!i_\pm^*(\Phi_f\cf)\bigr)_{(q,q)}
\simeq (\Phi_f\cf)_{q\oplus q}.
\]
    The identifications follow from the well known fact that $\Phi_g\hyp^\pm\simeq\hyp^\pm\Phi_f$.
    For the inclusion $i$ of the fixed locus, both $I_\pm$ are obtained by applying $\hyp^\pm$ to $u\colon \cf\ra i_*i^*\cf$.
    Since $i$ is closed, vanishing cycles commute with $i_*$.
    By equivariance, both $\Phi_g I_\pm$ induce the same stalk map $(\Phi_f u)_{q\oplus q}$, so $I_-^{-1}I_+$ induces the identity.
    Finally $\gl_2(\CC)$ fixes $q\oplus q$ and preserves $f$, so $w$ acts trivially on $(\Phi_f\cf)_{q\oplus q}$.
    Its action on $\CC[t]$ is $t\mapsto-t$.
\end{proof}

\subsection{An open orbit in the characteristic fibre}
\begin{lemma}\label{L:open-orbit}
    Let $p\colon \bB\times\mathbf{W}\ra\bB$ be the projection of complex vector spaces.
    Let a connected algebraic group $J$ act on $\bB$ and $\mathbf{W}$, commuting with the action $t\cdot(b,w)=(b,tw)$ of $\gm$.
    Let $\mathcal{P}$ be a $J\times\gm$-equivariant perverse sheaf on $\bB\times\mathbf{W}$, $g\colon \bB\ra\CC$ a $J$-invariant regular function, and $q\in g^{-1}(0)$ a $J$-fixed point.
    Suppose that for a neighbourhood $\bB^\circ$ of $q$ and a $J$-orbit $\bU\subset\mathbf{W}$ with connected stabilizer,
    \[\{(b,w)\in\bB^\circ\times\mathbf{W}:
             (b,w;dg_b,0)\in\siso(\mathcal{P})\}
          =\{q\}\times\overline{\bU},
    \, \operatorname{codim}_{\overline{\bU}}
             (\overline{\bU}\setminus\bU)\ge2.\]
    Then $(q,dg_q)\in\siso({}^p\!\tH^{\dim\bU}p_!\mathcal{P})$.
\end{lemma}
\begin{proof}
    Fix $u\in\bU$ and an affine subspace $\bS\subset\mathbf{W}$ through $u$ with $\mathbf{W}=T_u\bU\oplus T_u\bS$.
    Choose a local holomorphic section $\sigma\colon \bU^\circ\ra J$ of $j\mapsto ju$ with $\sigma(u)=1$, where $\bU^\circ$ is a sufficiently small neighbourhood of $u$ in $\bU$.
    The map
    \[a\colon \bU^\circ\times\bB\times\bS\ra \bB\times\mathbf{W},\, (v,b,w)\mapsto(\sigma(v)b,\sigma(v)w)\]
    is a local analytic isomorphism at $(u,q,u)$.
    On a product neighbourhood of this point, equivariance and the $J$-invariance of $g$ give
    \[a^*\mathcal{P}\simeq\uc_{\bU^\circ}[\dim\bU]\boxtimes
        \bigl(\mathcal{P}|_{\bB\times\bS}[-\dim\bU]\bigr),
    \, (g\circ p\circ a)(v,b,w)=g(b).\]
    Near $u$, $\bS\cap\overline{\bU}=\{u\}$.
    Thus on $\bB\times\bS$ the differential graph meets the singular support of $\mathcal{P}|_{\bB\times\bS}[-\dim\bU]$ in the isolated point $((q,u);dg_q,0)$.
    \Cref{T:vanishing-support} applied to this perverse sheaf gives a nonzero vanishing-cycle stalk at $(q,u)$.
    It follows that $(\Phi_{g\circ p}\mathcal{P})|_{\{q\}\times\bU}[-\dim\bU]$ is a nonzero local system.
    It is constant since $J_u$ is connected.

    Over $\bB^\circ$, $\Phi_{g\circ p}\mathcal{P}$ is supported on $\{q\}\times\overline{\bU}$, which we identify with $\overline{\bU}$.
    Its restriction to the closed complement belongs to ${}^pD^{\le0}$, since restriction preserves the support inequalities $\dim\supp\cH^j\le-j$.
    As $\dim(\overline{\bU}\setminus\bU)\le\dim\bU-2$,
    \[\HH_c^j(\overline{\bU}\setminus\bU,\Phi_{g\circ p}\mathcal{P})=0 \,(j\ge\dim\bU-1).\]
    Localization gives
    \[\HH_c^{\dim\bU}(\overline{\bU},\Phi_{g\circ p}\mathcal{P}) \simeq \HH_c^{\dim\bU}(\bU,\Phi_{g\circ p}\mathcal{P})\ne0.\]
    Since vanishing cycle behave well with respect these push-forwards, see for example \cite[Proposition 3.2]{Descombes2025Hyperbolic}, $\Phi_g p_!\mathcal{P}\simeq p_!\Phi_{g\circ p}\mathcal{P}$ is supported locally at $q$.
    On a point, perverse and ordinary cohomology agree.
    Since $\Phi_g$ is perverse-exact, the preceding group is $\tH^0\bigl(\Phi_g\,{}^p\!\tH^{\dim\bU}p_!\mathcal{P}\bigr)_q$.
    Its nonvanishing gives the claimed inclusion in the singular support.
\end{proof}

\subsection{Fourier-Sato transform}\label{S:fourier}
Let $\bX,\mathbf{W}$ be complex vector spaces.
On
\[\{(z,w,\eta)\in\bX\times\mathbf{W}\times\mathbf{W}^*: \operatorname{Re}\eta(w)\le0\}\]
let $p_1(z,w,\eta)\coloneq (z,w)$ and $p_2(z,w,\eta)\coloneq (z,\eta)$.
For a $\CC$-constructible complex $\cf$ on $\bX\times\mathbf{W}$ conic under scalar multiplication on $\mathbf{W}$, put
\[\four_{\mathbf{W}}(\cf)\coloneq (p_2)_!p_1^*\cf[\dim_{\CC}\mathbf{W}] \,\text{on }\bX\times\mathbf{W}^*.\]
This functor is perverse-exact.
By \cite[Theorem~5.5.5 and Proposition~10.3.18]{KashiwaraSchapira1990Sheaves},
\[\siso(\four_{\mathbf{W}}\cf)=\kappa_{\mathbf{W}}(\siso(\cf)),
\, \kappa_{\mathbf{W}}(z,w;\zeta,\eta)\coloneq (z,\eta;\zeta,-w).\]

Let $\db\coloneq \db_2+\db_1$.
As in \cite[\S4 and Appendix~A]{Droschl2026Jantzen}, take $\lambda=(1,0)$ and let $\chi_\lambda\colon \gm\ra\gdb$ act by $\mathrm{diag}(tI_{d_{i,2}},I_{d_{i,1}})$ on $\CC^{d_{i,2}}\oplus\CC^{d_{i,1}}$.
The weight spaces of $\chi_\lambda$ on $\ep$ of weights $0,1,-1$ are respectively
\[\ep^0=\mathbf{E}_{\db_2}\times\mathbf{E}_{\db_1},\,
\mathbf{V}_+=\bigoplus_i\hom(\CC^{d_{i,1}},\CC^{d_{i+1,2}}),\,
\mathbf{V}_-=\bigoplus_i\hom(\CC^{d_{i,2}},\CC^{d_{i+1,1}}).\]
Define $\gamma\colon \gm\ra\gdb$ by
\[\gamma(t)_i\coloneq \mathrm{diag}(t^{r_i}I_{d_{i,2}},t^{s_i}I_{d_{i,1}}), \, (r_0,s_0)=(0,0),\, (r_{i+1},s_{i+1})=(s_i,r_i+1).\]
On $\hom(\CC^{d_{i,2}}\oplus\CC^{d_{i,1}},\CC^{d_{i+1,2}}\oplus\CC^{d_{i+1,1}})$ its four block weights, read row by row, are $s_i-r_i,0,1,1-s_i+r_i$, with $s_i-r_i\in\{0,1\}$.
Let $\bB_j$ be the $\gamma$-weight-$j$ space in $\ep^0$.
On $\ep$ the two weight spaces are $\bB_0\oplus\mathbf{V}_+$ and $\bB_1\oplus\mathbf{V}_-$.
For a $\gdb$-equivariant complex $\cf$ we may therefore form
\[\widehat{\cf}\coloneq \four_{\bB_1\oplus\mathbf{V}_-}(\cf),
\,
\widehat{\mathbf{E}}_{\db}\coloneq 
   \underbrace{(\bB_0\oplus\bB_1^*)}_{\widehat{\mathbf{E}}_{\db}^0}
                     \oplus\mathbf{V}_+\oplus\mathbf{V}_-^*.\]
Let $p\colon \widehat{\mathbf{E}}_{\db}\ra\widehat{\mathbf{E}}_{\db}^0$ be the projection and $i'(z)=(z,0,0)$ its zero section.
On the fibres of $p$, $\chi_\lambda(t)$ acts by multiplication by $t$.
In the original cotangent bundle let
\[(T^*\ep)^+ \coloneq \{(q,\xi):(q_i)_{21}=(\xi_i)_{21}=0\text{ for all }i\}, \, p^+\colon (T^*\ep)^+\ra T^*\ep^0\]
be the upper triangular locus and its diagonal-block projection.
For $(a,\alpha)=\kappa_{\bB_1\oplus\mathbf{V}_-}(q,\xi)$ and $\beta\in T^*_{p(a)}\widehat{\mathbf{E}}_{\db}^0$, the trace pairing gives
\[\alpha=(dp_a)^*\beta
\,\Longleftrightarrow\,
(q,\xi)\in(T^*\ep)^+
\,\text{and}\, (p(a),\beta)=\kappa_{\bB_1}\bigl(p^+(q,\xi)\bigr).\]
At $i'(z)$ the dual variable in $\mathbf{V}_-^*$ is zero.
The kernel condition reduces to the one for $\four_{\bB_1}$, and the direct image along $\mathbf{V}_-$ gives $\hyp^-$.
By base change, duality and contraction along $\mathbf{V}_+\oplus\mathbf{V}_-^*$ (\textit{cf.}\ \cite[Appendix~A.3, proof of Lemma~A.2]{Droschl2026Jantzen}),
\[(i')^*\widehat{\cf}\simeq\four_{\bB_1}(\hyp^-\cf)[\dim\mathbf{V}_-],\]
\[p_!\widehat{\cf}\simeq(i')^!\widehat{\cf}
           \simeq\four_{\bB_1}(\hyp^+\cf)[-\dim\mathbf{V}_-].\]

\subsection{Rigid components in singular supports}\label{S:detection}
\begin{theorem}\label{T:detection}
    Let $\mathbf{C}_1=\mathbf{C}_{\oo_1}\in\comp_{\db_1}$ be rigid.
    If a simple $\bG_{\db_1}$-equivariant perverse sheaf $\mathcal{Q}$ on $\mathbf{E}_{\db_1}$ satisfies $\mathbf{C}_1\subseteq\siso(\mathcal{Q})$, then $\mathcal{Q}\simeq\ic{\oo_1}$.
    Consequently $\mathbf{C}_1$ has multiplicity one in $\cc(\ic{\oo_1})$ and multiplicity zero in the characteristic cycle of every other simple equivariant perverse sheaf.
\end{theorem}
\begin{proof}
    Put $\db_2=\db_1$ and $\mathcal{P}=\mathrm{IC}_{\pi_1}=\ic{\oo_1}$.
    For both $\mathcal{P}$ and $\mathcal{Q}$, the graph of $df_1$ meets the singular support locally only at $x_1=(q,\xi)$ by \Cref{L:quadratic}.
    Thus $(\Phi_{f_1}\mathcal{P})_q$ and $(\Phi_{f_1}\mathcal{Q})_q$ are nonzero in degree zero by \Cref{T:vanishing-support}.
    Apply \Cref{T:jantzen} to the leading intertwiner from $\pi_1\times\pi_2$ to $\pi_2\times\pi_1$, where $\mathbf{C}_2\in\comp_{\db_2}$ is determined by $\mathcal{Q}=\mathrm{IC}_{\pi_2}$.
    Its image is nonzero.
    For the intersection cohomology sheaf $\cf$ of any constituent of this image, $\hyp^+\cf$ contains a shifted copy of $\mathcal{P}\boxtimes\mathcal{Q}$ as an equivariant direct summand.

    Let $j\colon (\mathcal{P}\boxtimes\mathcal{Q})[-n]\ra\hyp^+\cf$ be the inclusion of this summand and let $r$ be a projection with $rj=\mathrm{id}$.
    Write $g\coloneq f_1\boxplus f_1$.
    Consider the localized composite
    \[(\mathcal{P}\boxtimes\mathcal{Q})[-n]\xrightarrow{j}\hyp^+\cf
    \xrightarrow{R_{\mathrm{hyp}}(\cf)}\hyp^-\cf
    \xrightarrow{w}s^*\hyp^+\cf
    \xrightarrow{s^*r}(\mathcal{Q}\boxtimes\mathcal{P})[-n].\]
    On the vanishing-cycle stalk at $(q,q)$, transport by $s$ takes $s^*r$ to $r$.
    By \Cref{L:exchange} the induced map preserves the polynomial lattices and specializes at $t=0$ to $\Phi_g(rj)=\mathrm{id}$.
    This stalk is nonzero by Thom-Sebastiani.

    On the other hand, $\chi(\gm)$ acts trivially on the fixed locus and the above composition equals
    \[\sum_{k\ge0}a_k t^{-k},\, a_k\in\ext^{2k}(\mathcal{P}\boxtimes\mathcal{Q},\mathcal{Q}\boxtimes\mathcal{P}),\]
    since the degree of $t$ is $2$.
    By Thom-Sebastiani the unshifted vanishing-cycle stalks on both sides lie in degree zero.
    Thus only $a_0$ can act on them.
    In particular $\hom(\mathcal{P}\boxtimes\mathcal{Q},\mathcal{Q}\boxtimes\mathcal{P})\ne0$.
    These perverse sheaves are simple, so $\mathcal{P}\simeq\mathcal{Q}$.
    The multiplicity assertion follows from \Cref{L:lusztig}.
\end{proof}

\subsection{Hyperbolic restriction for a rigid summand}\label{S:powers}
Let $\mathbf{C}_1\in\comp_{\db_1}$ be rigid, let $x_1$ lie in its open orbit, and let $\mathbf{C}_2\in\comp_{\db_2}$.
Write
\[\mathbf{C}_1^{\oplus N}\coloneq \overline{\bG_{N\db_1}\cdot x_1^{\oplus N}}.\]
The module $x_1^{\oplus N}$ is rigid since $\ext^1_\Pi(x_1^{\oplus N},x_1^{\oplus N})=\ext^1_\Pi(x_1,x_1)^{\oplus N^2}=0$.

\begin{prop}\label{prop:top-restriction}
    For the ordered blocks $(\db_2,N\db_1)$ and all sufficiently large $N$,
    \[\mathbf{C}_2\times\mathbf{C}_1^{\oplus N}\subseteq
    \siso\bigl({}^p\!\tH^n\hyp^+\mathrm{IC}_{\pi_{\mathbf{C}_1^{\oplus N}*\mathbf{C}_2}}\bigr),
    \, n=\hom(\mathbf{C}_2,\mathbf{C}_1^{\oplus N})-\langle N\db_1,\db_2\rangle.\]
\end{prop}
\begin{proof}
    Fix a generic $x_2\in\mathbf{C}_2$ and put $\cf=\mathrm{IC}_{\pi_{\mathbf{C}_1^{\oplus N}*\mathbf{C}_2}}$.
    With the graded splitting fixed and the standard inclusion and projection, the spaces of extensions are
    \[\mathbf{L}\coloneq \{\,0\ra x_2\ra z\ra x_1\ra0\,\},\,
      \hom_\CC(\CC^N,\mathbf{L})=\{\,0\ra x_2\ra z\ra x_1^{\oplus N}\ra0\,\}.\]
    Put $\db\coloneq \db_2+N\db_1$.
    The second space identifies, by its middle terms, with $(p^+)^{-1}(x_2,x_1^{\oplus N})\cap\mathbf{\Lambda}(\db)$.
    By the definition of the generic extension, \Cref{L:lusztig} and the fibre calculation in \cite[proof of Theorem~5.4]{Droschl2026Jantzen},
    \[(p^+)^{-1}(x_2,x_1^{\oplus N})\cap\mathbf{\Lambda}(\db)
    \subseteq\mathbf{C}_1^{\oplus N}*\mathbf{C}_2\subseteq\siso(\cf)\subseteq\mathbf{\Lambda}(\db),\]
    \[N\dim\mathbf{L}-\dim\mathbf{V}_- =N\dim\hom_\Pi(x_2,x_1)-\langle N\db_1,\db_2\rangle=n.\]

    Apply \Cref{S:fourier} to $(\db_2,N\db_1)$ and write $(q,\xi)=\kappa_{\bB_1}(x_2,x_1^{\oplus N})$.
    The images of $x_2$ and $x_1^{\oplus N}$ in the two diagonal cotangent bundles are smooth points of unique components, by genericity and rigidity, respectively.
    On the $\db_2$-block choose a quadratic polynomial with Hessian graph complementary to the component's tangent space at the image of $x_2$.
    On the $N\db_1$-block take the $\gl_N(\CC)$-invariant quadratic polynomial of \Cref{L:quadratic} at the image of $x_1^{\oplus N}$.
    Choose their sum $g$ with $g(q)=0$ and $dg_q=\xi$.
    Each differential graph meets its component transversely in complementary dimensions.
    Taking their product therefore gives, on a neighbourhood $\bU$ of $q$ in $\widehat{\mathbf{E}}_{\db}^{0}$,
    \[\Gamma_{dg}\cap
    \kappa_{\bB_1}\bigl(\mathbf{\Lambda}(\db_2)\times\mathbf{\Lambda}(N\db_1)\bigr)
         \cap T^*\bU=\{(q,\xi)\}.\]

    Since $d(g\circ p)_a=(dp_a)^*dg_{p(a)}$, the cotangent formula of \Cref{S:fourier} gives
    \[\kappa_{\bB_1\oplus\mathbf{V}_-}^{-1}\!\left(\Gamma_{d(g\circ p)}\right)
      =(p^+)^{-1}\!\left(\kappa_{\bB_1}^{-1}(\Gamma_{dg})\right).\]
    The diagonal blocks of an upper triangular $\Pi$-module are $\Pi$-modules.
    Thus over $\bU$ the only possible diagonal blocks are $(x_2,x_1^{\oplus N})$, and the entire fibre over this pair lies in $\siso(\cf)$.
    It follows that
    \[\Gamma_{d(g\circ p)}\cap\siso(\widehat{\cf})\cap T^*(p^{-1}(\bU))
    =\kappa_{\bB_1\oplus\mathbf{V}_-}\!
       \left((p^+)^{-1}(x_2,x_1^{\oplus N})\cap\mathbf{\Lambda}(\db)\right).\]
    Projection to $p^{-1}(q)$ identifies the right-hand side with $\hom_\CC(\CC^N,\mathbf{L})$ via the upper-right arrow blocks.

    For $N>\dim\mathbf{L}$ the surjections $u\colon \CC^N\twoheadrightarrow\mathbf{L}$ form one $\gl_N(\CC)$-orbit.
    The stabilizer of $u$ is an extension of $\gl(\ker u)$ by $\hom_\CC(\mathbf{L},\ker u)$ and hence is connected.
It is easy to see that we have a bound for the codimension is at least $N-\dim\mathbf{L}+1\ge2$ for the complement if $\mathbf{L}\ne0$.
    If $\mathbf{L}=0$, the complement is empty.
    \Cref{L:open-orbit} and the zero-section formula of \Cref{S:fourier} now give
    \[(q,\xi)\in\siso\bigl({}^p\!\tH^{N\dim\mathbf{L}}p_!\widehat{\cf}\bigr)
             =\kappa_{\bB_1}\bigl(\siso({}^p\!\tH^n\hyp^+\cf)\bigr).\]
    Thus $(x_2,x_1^{\oplus N})\in\siso({}^p\!\tH^n\hyp^+\cf)$.
    Varying $x_2$ in the generic locus and $x_1^{\oplus N}$ in its open orbit proves the inclusion.
\end{proof}

\section{Applications to representation theory}\label{S:applications}
We now come to the two main theorems of the note.
\subsection{Irreducibility of the square}
\begin{corollary}\label{C:square}
    If $\mathbf{C}_1$ is rigid, then $\pi_1$ is $\square$-irreducible, that is, $\pi_1\times\pi_1$ is irreducible.
\end{corollary}
\begin{proof}
    Fix $x_1=(q,\xi)$ in the open orbit of $\mathbf{C}_1$ and let $\sigma$ be a constituent of $\pi_1\times\pi_1$.
    Since $\ext^1(\mathbf{C}_1,\mathbf{C}_1)=0$, \Cref{T:extzero} gives $\mathbf{C}_1*\mathbf{C}_1\subseteq\siso(\mathrm{IC}_{\sigma})$.
    The component $\mathbf{C}_1*\mathbf{C}_1$ contains the rigid point $x_1\oplus x_1$, so \Cref{T:detection} gives $\sigma=\pi_{\mathbf{C}_1*\mathbf{C}_1}$.
    Write $\pi_1=\Z_\rho(\fm)$. Then $\pi_{\mathbf{C}_1*\mathbf{C}_1}=\Z_\rho(2\fm)$, which occurs with multiplicity one, proving the claim.
\end{proof}

\subsection{Poles and socles}\label{S:poles-socles}
\begin{theorem}\label{T:poles-socles}
    Let $\mathbf{C}_1\in\comp_{\db_1}$ be rigid and let $\mathbf{C}_2\in\comp_{\db_2}$.
    Then
    \[
     \Lambda(\pi_1,\pi_2)=\hom(\mathbf{C}_2,\mathbf{C}_1),\,
     \soc(\pi_1\times\pi_2)=\pi_{\mathbf{C}_1*\mathbf{C}_2}.
    \]
\end{theorem}
\begin{proof}
    By \Cref{C:square} and \cite[Theorem~2.3, (R2)]{LapidMinguez2026Socle}, $\pi_1^{\times N}$ is irreducible for every $N$.
    Its component is $\mathbf{C}_1^{\oplus N}$.

    Since $\comp_{\db_2}$ is finite, choose $N$ so that \Cref{prop:top-restriction} holds for every $\mathbf{C}_2\in\comp_{\db_2}$.
    By $\siso(\mathcal{P}\boxtimes\mathcal{Q})=\siso(\mathcal{P})\times\siso(\mathcal{Q})$ and \Cref{T:detection} applied to the second factor of a simple summand, there is a $\mathbf{C}'_2\in\comp_{\db_2}$ with $\pi'_2=\pi_{\mathbf{C}'_2}$ such that
    \[\mathrm{IC}_{\pi'_2}\boxtimes\mathrm{IC}_{\pi_1^{\times N}}
    \hra {}^p\!\tH^n(\hyp^+\mathrm{IC}_{\pi_{\mathbf{C}_1^{\oplus N}*\mathbf{C}_2}}),
    \, \mathbf{C}_2\subseteq\siso(\mathrm{IC}_{\pi'_2}).\]
    Since $\mathbf{C}_2\subseteq\siso(\mathrm{IC}_{\pi'_2})$, \Cref{T:jantzen} bounds the degree of this same summand in every $\hyp^+\mathrm{IC}_\sigma$ by $\hom(\mathbf{C}_2,\mathbf{C}_1^{\oplus N})-\langle N\db_1,\db_2\rangle=n$.
    The multiplicity formula in the same theorem and \cite[\S4.1, (I4)]{LapidMinguez2026Socle} give
    \[
     \Lambda(\pi_1^{\times N},\pi'_2)
       =n+\langle N\db_1,\db_2\rangle=N\hom(\mathbf{C}_2,\mathbf{C}_1),\]
    \[
     \soc(\pi_1^{\times N}\times\pi'_2)
       =\mathrm{im}J_{\pi_1^{\times N},\pi'_2}
         =\pi_{\mathbf{C}_1^{\oplus N}*\mathbf{C}_2}.
    \]

    For each $\mathbf{C}_2$ choose such a $\mathbf{C}'_2$ and set $f\colon \comp_{\db_2}\ra\comp_{\db_2}$, $f(\mathbf{C}_2)=\mathbf{C}'_2$. This is injective and hence a permutation. Indeed, the socle depends only on $f(\mathbf{C}_2)$ and determines $\mathbf{C}_1^{\oplus N}*\mathbf{C}_2$.
    Rigid cancellation therefore makes $f$ injective.
    For $\mathbf{C}_2=\mathbf{C}_\oo$ and $f(\mathbf{C}_2)=\mathbf{C}_{\oo'}$, we have that $\overline{\oo}\subseteq\overline{\oo'}$ since $\mathbf{C}_2\subseteq\siso(\mathrm{IC}_{\pi'_2})$.
    Choose $k>0$ with $f^k=\mathrm{id}$. This forces $f$ to be the identity and hence proves the claim.

    It remains to pass from large $N$ to $N=1$.
    By \cite[\S4.1, (I2)]{LapidMinguez2026Socle} and \Cref{T:extzero},
    \[N\hom(\mathbf{C}_2,\mathbf{C}_1)=\Lambda(\pi_1^{\times N},\pi_2)
    = N\Lambda(\pi_1,\pi_2).\]
    Thus $\Lambda(\pi_1,\pi_2)=\hom(\mathbf{C}_2,\mathbf{C}_1)$.
    For $N$ sufficiently large, we thus have by \cite[(2.11a) and (2.15a)]{LapidMinguez2026Socle},
    \[
     \soc\bigl(\pi_1^{\times N}\times
           \soc(\pi_1\times\pi_2)\bigr)
     =\soc(\pi_1^{\times(N+1)}\times\pi_2)
     =\pi_{\mathbf{C}_1^{\oplus(N+1)}*\mathbf{C}_2},\]
    \[\pi_{\mathbf{C}_1^{\oplus(N+1)}*\mathbf{C}_2}=\pi_{\mathbf{C}_1^{\oplus N}*(\mathbf{C}_1*\mathbf{C}_2)}
     =\soc(\pi_1^{\times N}\times\pi_{\mathbf{C}_1*\mathbf{C}_2}).\]
    Cancelling $\pi_1^{\times N}$ gives $\soc(\pi_1\times\pi_2)=\pi_{\mathbf{C}_1*\mathbf{C}_2}$.
\end{proof}
\bibliographystyle{abbrv}
\bibliography{References}
\end{document}